\documentclass[12pt]{article}

\usepackage{amsthm}

\usepackage[left=1cm,right=1cm,top=0.5cm,bottom=1.5cm,bindingoffset=0cm]{geometry}

\usepackage[T2A]{fontenc}
\usepackage[utf8]{inputenc}
\usepackage[english]{babel}
\usepackage{amsmath}
\usepackage{amsfonts}
\usepackage{mathtools}
\usepackage{systeme}
\usepackage{blindtext}
\usepackage{amssymb}
\usepackage{hyperref}
\usepackage{csquotes}
\usepackage{bbm}
\usepackage[
backend=biber,
style=numeric,
sorting=none
]{biblatex}
\usepackage[normalem]{ulem}
\newtheorem{theorem}{Theorem}

\newtheorem{lemma}{Lemma}[section]
\newtheorem*{lemma*}{Lemma}
\newtheorem*{den*}{Denotion}

\newtheorem*{remark*}{Remark}

\theoremstyle{remark}
\newtheorem*{remark}{Remark}

\theoremstyle{definition}
\newtheorem{definition}{Definition}[section]

\newcommand{\rk}{\mathrm{rk}}
\newcommand{\Int}{\mathrm{Int}}
\newcommand{\centr}{\mathrm{center}}
\newcommand{\ex}{\mathrm{ex}}
\newcommand{\shadow}[2]{\partial^{(#1)}(#2)}
\newcommand{\cG}{\mathcal{G}}
\newcommand{\cGp}{\mathcal{G}^{\prime}}
\newcommand{\cF}{\mathcal{F}}
\newcommand{\cA}{\mathcal{A}}

\newcommand{\skob}[1]{\left(#1\right)}

\title{New lower bound on $\chi(G(n,r,s))$}
\date{}
\author{M. M. Koshelev}
\begin{document}
\maketitle

\begin{abstract}
    In this paper we study the chromatic number of $G(n,r,s)$ graphs. The vertices of these graphs are all $r$-element subsets of set $[n] = \{1, \dotsc, n\}$. And two sets are connected with an edge if and only if they intersect in exactly $s$ elements. We prove that for $r > 2s + 2$ and $n > n_0(r,s)$ we can strengthen the trivial lower bound $\chi(G(n,r,s)) \geq \binom{n}{r} / \alpha(G(n,r,s))$ by a factor $1+c$ for some $c > 0$.
\end{abstract}

\section{Introduction}

In this paper we study one particular family of distance graphs called $G(n,r,s)$ graphs or generalized Johnson graphs. The vertices of such graphs are all possible $r$-element subsets of a set $[n] = \{1, \dotsc, n\}$. An edge is drawn between two vertices if and only if the corresponding sets intersect in exactly $s$ elements.

Generalized Johnson graphs have many applications in combinatorial geometry, coding theory and other branches of combinatorics (see, for example, \cite{Codes,Codes2,FrW,Spectrum,RaiMetaAlphaChrom}). A lot of literature studies various properties of these graphs (see, for example, \cite{FrFu,RaiMeta,MSp,Shu1,Shu2,ListChrom26}).

One of the main directions in the study of $G(n,r,s)$ graphs concerns their independence numbers and chromatic numbers (see, for example, the survey~\cite{RaiMetaAlphaChrom} and the recent paper~\cite{AKKR}).
Considerable attention has also been paid to random subgraphs of these graphs and their various modifications.
The independence numbers and chromatic numbers of random subgraphs were studied in~\cite{BGPR14,Pyad1Eng,Gus15,Pyad16a,Pyad2Eng,DK17,Pyad3}, while the stability of the independence number under random edge deletion was investigated in~\cite{Pyad15,BNR,BBN,Das,BKL,PR16,PyadBug,Rai17,Pyaderkin2019MathNotes,PyaderkinFix,KR26}.
For further results on the chromatic numbers of random Kneser graphs and related graphs, see~\cite{Kup16,KiR17,KRdGn,KKG22}.
Related stability questions for the graphs $G(n,r,<s)$, in which edges join pairs of subsets intersecting in fewer than $s$ elements, were studied in~\cite{OR20,KOR21,RK22,PR26a,PR26b}.

In this paper we focus on the chromatic number of $G(n,r,s)$ graphs in the regime where $r$ and $s$ are fixed, $r \geq 2s+2$, and $n > n_0(r,s)$. In this regime little is known about the behavior of chromatic number. Indeed, the best known lower bound is a standard lower bound
$$
\chi(G) \geq \frac{|V_G|}{\alpha(G)}
$$
combined with the results of Frankl and F\"uredi (see \cite{FrFu}) that show $\alpha(G(n,r,s)) = \binom{n-s-1}{r-s-1}$. Note that while the bound $|V_G|/\alpha(G)$ is general, it is also quite powerful. Indeed, this bound is asymptotically tight for almost all graphs~\cite{BE76,Bol88} and for many families of graphs. For example, the theorem of Pippenger and Spencer~\cite{PS89} implies that it is asymptotically tight for line graphs of $d$-regular $k$-uniform hypergraphs with fixed $k$, $d\to\infty$ and maximum codegree $o(d)$.

The upper bound can be formulated in terms of the Turan number $T(n,r,s+1)$ (see \cite{Fr85,FrFu86,AFL86,BKK15,Gus15}). Indeed, let $T(n,r,s+1)$ be the minimum number of $(s+1)$-element subsets of $[n]$ such that any $r$-element subset of $[n]$ contains at least one of these $(s+1)$-element subsets. It is almost immediate that $T(n,r,s+1) \geq \chi(G(n,r,s))$. For bounds on Turan numbers see, for example, \cite{Sid95,Kee11,Pik25,LP26}. The two bounds combined show that $\chi(G(n,r,s)) = \Theta(n^{s+1})$, but the correct asymptotics is not known. We make the first step towards this problem by showing that in case $r > 2s+2$ the lower bound can be improved by a factor of $1 + c$ for some positive $c$. 

\begin{theorem}\label{mainTh}
    Assume that $r \geq 2s+3$ and $n > n_0(r,s)$. Then there exists $c > 0$ such that $$\chi(G(n,r,s)) > \frac{1 + c}{\binom{r}{s+1}}\binom{n}{s+1}.$$
\end{theorem}

Let us emphasize that the case $r \geq 2s+3$ is quite different from the case $r \leq 2s+1$. For fixed $r$ and $s$ with $r\leq 2s+1$ and $r-s$ a prime power, the upper bound of Zakharov~\cite{ZChrom} and the Frankl--Wilson bound on the independence number~\cite{FrW} show that $|V_G|/\alpha(G)$ is asymptotically tight. For $r-s=1$, each $(r-1)$-set lies in at most one member of an independent family, so $|V_G|/\alpha(G)\geq n-r+1$, which also matches Zakharov's upper bound asymptotically.

Prior to this work we were aware of only two subfamilies of $G(n,r,s)$ for which this lower bound was known not to be asymptotically tight. The first consists of the Kneser graphs $G(n,r,0)$ with fixed $r\geq 2$. Lov\'asz~\cite{Lov78} proved that $\chi(G(n,r,0))=n-2r+2$ for $n\geq 2r$. The second consists of the graphs $G=G(2r,r,s)$ with $1\leq s=o(\sqrt{r})$. In this case $\chi(G)\geq s+2$, while $|V_G|/\alpha(G)\leq 2+o(1)$ as $r\to\infty$ (see Bobu and Kupriyanov~\cite{BK16}).

To prove Theorem \ref{mainTh} we need a result about the structure of big independent sets. To this end we prove the following theorem.

\begin{theorem}
    \label{stability}
    Fix $\varepsilon > 0$ and $r \geq 2s + 3$. Let $n > n_0(r,s)$. There exists $\delta = \delta(\varepsilon) > 0$ such that for any independent set $\cA$ in $G(n, r, s)$ with $|\cA| > (1-\delta(\varepsilon))\binom{n-s-1}{r-s-1}$ we have $d(\cA) > (1-\varepsilon)\binom{n-s-1}{r-s-1}$, where $d(\cA) = \min_{S \in \binom{n}{[s+1]}}|\cA \setminus \cA[S]|$.
\end{theorem}

Informally speaking, this theorem shows that for big enough $n$ and fixed $r \geq 2s+3$ all big independent sets can be approximated by a star.

The rest of the paper is organized as follows. In section 2 we formulate auxiliary results and definitions that are used in the proof of Theorems \ref{stability} and \ref{mainTh}. In section 3 we prove Theorem \ref{stability}. Finally, in section 4 we use this theorem to prove Theorem \ref{mainTh}. 

\section{Preliminaries}

Let us introduce auxiliary definitions and results. The key part of the proof of Theorem \ref{stability} is the following structural theorem due to Jiang and Longbrake (see \cite{JiangLongbrake2026}). Before we state it we need to introduce a bunch of definitions.

\begin{definition}
    Let $\cA$ be a set of vertices of $G(n, r, s)$ such that there exists a partition of $[n] = \{1, \dotsc, n\}$ into $r$ subsets $[n] = X_1 \sqcup \dotsc \sqcup X_r$ with the following property: for each $v \in \cA$ and each $i \leq r$ we have $|v \cap X_i| = 1$. We call such sets $r$-partite with parts $X_1, \dotsc, X_r$. 
\end{definition}

\begin{definition}
    Let $\cA$ be a set of vertices of $G(n, r, s)$. Consider a vertex $v \in \cA$. The set $\cA|_v = \{u \cap v \mid u \in A \setminus \{v\}\}$ is called the trace of $v$ in $\cA$.
\end{definition}

\begin{definition}
    Let $\cA$ be an $r$-partite set of vertices of $G(n, r, s)$ with parts $X_1, \dotsc, X_r$. Define projection $\pi_{\cA} : 2^{[n]} \to 2^{[r]}$ as follows.
    $$
        \pi_{\cA}(Y) = \{i \in [r] \mid Y \cap X_i \neq \varnothing\}.
    $$
\end{definition}

\begin{definition}
    Let $\cA$ be an $r$-partite set of vertices of $G(n, r, s)$ with parts $X_1, \dotsc, X_r$. The set 
    $$
        \textrm{Int}(\cA) = \{\pi_{\cA}(u \cap v) \mid u, v \in \cA, u \neq v\}
    $$
    is called the intersection structure of $\cA$.
\end{definition}

\begin{definition}
    Let $\cA$ be an $r$-partite set of vertices of $G(n, r, s)$ with parts $X_1, \dotsc, X_r$. Consider a vertex $v$ from $\cA$ and a set $J \subset [k]$. We call $v_J := v \cap \left(\bigcup_{j \in J} X_j\right)$ the narrowing of $v$ on $J$.
\end{definition}

We also need the following denotation.

$$
    A(X) = \{v \setminus X \mid v \in A, X \subseteq v\}.
$$

We are finally ready to formulate the theorem.

\begin{theorem}[\cite{JiangLongbrake2026}]
    \label{struct}
    Let $\cA$ be a set of vertices of $G(n,r,s)$. Fix an integer, $a$ such that $a \geq 2r$. There exists $c = c(r, a) > 0$ (note that $c$ does not depend on $\cA$) and $\cA^{\prime} \subset \cA$ such that
    \begin{enumerate}
        \item $\cA^{\prime}$ is $r$-partite;

        \item $|
        \cA^{\prime}| \geq c(r, a) |\cA|$;

        \item For each $J \in \textrm{Int}(\cA^{\prime})$ and each $v \in \cA^{\prime}$ we have
        $$
            \cA^{\prime}(v_J) \geq \max\left\{a, \frac{|\cA^{\prime}|}{2rn^{|J|}}\right\}.
        $$

        \item For each $J \in \textrm{Int}(\cA^{\prime})$ and each $v \in \cA^{\prime}$ $C = \cA^{\prime}(v_J)$ is $a$-diverse (that is, $|C(\{i\})| \leq \frac{1}{a}|C|$ for each $i \in [n]$).

        \item $\textrm{Int}(\cA^{\prime})$ is closed under intersections.
    \end{enumerate}
\end{theorem}

%%%%%%%%%%%%%%%%%%%%%%%

The second theorem we need is the famous Kruskal--Katona theorem (see \cite{Kruskal1963, Katona1968}). Let us start with the definition of the $i$-shadow.

\begin{definition}
    Let $\mathcal{F}$ be a family of sets. Define its $i$-shadow as the family of all $i$-element sets $U$ such that there is at least one set $F \in \mathcal{F}$ that is a superset of $U$. We will denote the $i$-shadow of $\mathcal{F}$ as $\partial^{(i)}(\mathcal{F})$.
\end{definition}

Now we are able to formulate the theorem

\begin{theorem}[\cite{Kruskal1963,Katona1968}]
    \label{KrKat}
    Let $|\mathcal{F}|$ be a family of $r$-element subsets. Let also $|\mathcal{F}| = \binom{x}{r} := \frac{x(x-1)\dotsc(x-r+1)}{r!}$, where $x$ may be non-integer. Then for each $s < r$ we have
    $$
        |\partial^{(s)}(\mathcal{F})| \geq \binom{x}{s}.
    $$
\end{theorem}

The next lemma we need was proved in \cite{FrFu}. In order to formulate it we need one more auxiliary definition.

\begin{definition}
    Let $\mathcal{M}$ be a family of subsets of $[r]$. Define its rank $\rk(\mathcal{M})$ as the minimum $l$ such that there exists $A \subset [r]$: $|A| = l$ and $A \nsubseteq M$ for any $M \in \mathcal{M} \setminus \{[r]\}$.
\end{definition}

The lemma we need gives us crucial information about the structure of systems with high rank.

\begin{lemma}[\cite{FrFu}, Lemma 5.5]
    \label{centre}
    Let $r$ and $s$ be two integers such that $r > 2s+2$. Let $\mathcal{M}$ be a family of subsets of $[r]$ with $\rk(\mathcal{M}) \geq r-s-1$. Assume that $\mathcal{M}$ is closed under intersection. Then one of the following holds.

    \begin{enumerate}
        \item There exists $M \in \mathcal{M}$ such that $|M| = s$;

        \item $\mathcal{M}$ consists of a set $M$ such that $|M| = s + 1$, all of its supersets and some of its subsets. In this case we call such $M$ the center of $\mathcal{M}$. 
    \end{enumerate}
\end{lemma}

The last lemma we need is due to Kupavskii and Shubin (see \cite{ShKup}). It gives us the desired lower bound on the rank and allows us to use Lemma \ref{centre}.

\begin{lemma}[\cite{ShKup}, Claim 11]
    \label{rank}
    Let $\cA$ be an $r$-partite set of vertices of $G(n, r, s)$ such that $|\cA| > \binom{n}{r-s-2}$. Then $\rk(\textrm{Int}(\cA)) \geq r - s - 1$.  
\end{lemma}

The final ingredient we need is the following supersaturation result due to Erd\H os ans Simonovits (see \cite{ErdSim}).

\begin{theorem}
    \label{supersaturation}
    Let $H$ be a $k$-uniform hypergraph on $h$ vertices. Define $\ex(H, n)$ as the maximum number of edges in a hypergraph on $n$ vertices without a subgraph $H$. Assume that $G$ is a $k$ uniform hypergraph with at least $\ex(H, n) + \varepsilon n^{k}$ edges. Then $G$ contains at least $\sigma(\varepsilon)n^h$ different subgraphs $H$ for some $\sigma(\varepsilon) > 0$.
\end{theorem}

\begin{remark}
    We use this theorem for $H = K_{r}^{(s+1)}$. For these graphs it is known due to de Caen (see \cite{deCaen}) that $$\ex(K_{r}^{(s+1)}, n) \leq \left(1-\frac{1}{\binom{r-1}{s}}+o(1)\right)\binom{n}{s+1}.$$ We can thus reformulate the theorem in the following way. If $$e(G) > \left(1-\frac{1}{\binom{r-1}{s}}+\varepsilon\right)\binom{n}{s+1},$$ we have at least $f(\varepsilon)\binom{n}{r}$ copies of $K_{r}^{(s+1)}$ in $G$ for all big $n$.
\end{remark}

\section{Proof of Theorem \ref{stability}}

\begin{proof}
    This proof goes along the lines of Kupavskii and Shubin paper \cite{ShKup} with slight modifications.

    Let us take some set of vertices $\mathcal{F}$ such that $|\mathcal{F}| = (1-\delta)\binom{n-s-1}{r-s-1}$. Fix $f = \ln n$. Also let $\delta$ be a positive constant such that the function
    $$
        R(x) = \frac{\binom{x}{r-s-1}}{\binom{x}{s}} = \frac{s!}{(r-s-1)!}(x-s)\dotsc(x-r+s+2)
    $$
    satisfies the inequality
    $$
        R(x) < (1-2\delta)R(n)
    $$
    for all $r-s-2 \leq x < (1-\varepsilon)n$. Note that it is possible since $R(x)$ is strictly increasing.

    We start by repeatedly using Theorem \ref{struct} to decompose (most of) $\mathcal{F}$ into $r$-partite subsets. That is, 
    $$
    \mathcal{F} = \mathcal{F}_1 \sqcup \mathcal{F}_2 \sqcup \dotsc \sqcup \mathcal{F}_m \sqcup \mathcal{F}_{m+1},
    $$
    where $\mathcal{F}_i$, $i \leq m$ all satisfy the properties from Theorem \ref{struct}, $|\mathcal{F}_{i}| > \frac{c(r)}{f}\binom{n}{r-s-1}$ and $|\mathcal{F}_{m+1}| \leq \frac{1}{f}\binom{n}{r-s-1}$. Also note that these bounds imply that $m = O(f)$.

    We know that all $\mathcal{F}_i$ are independent. We can now notice that since $|\mathcal{F}_i| > \binom{n}{r-s-2}$, we can apply Lemma \ref{rank} to show that $\rk(\Int(\mathcal{F}_i)) \geq r-s-1$. By virtue of Lemma \ref{centre} we can say that either there is a set $A \in \Int(\mathcal{F}_i)$ such that $|A| = s$ or $\Int(\mathcal{F}_i)$ has a center. Assume the former holds. This means that there exist two vertices from $\mathcal{F}_i$ such that they share exactly $s$ elements. This contradicts with the assumption that each $\mathcal{F}_i$ is independent. 
    
    We can thus assume that each of $\mathcal{F}_i$ has a center. This means that if we take the partition $X_{i,1} \sqcup \dotsc \sqcup X_{i, r}$ (recall that $\cF_i$ is $r$-partite) there exists a set $M_i \subset [r]$, $|M_i| = s+1$ such that for each $v \in \cF_i$ and each $j \in M_i$ we have $|X_{i,j} \cap v| = 1$. Let us define $\centr(v)$ as $v|_{M_i}$. Thus $\centr(v)$ is an $(s+1)$-element subset of $[n]$. 

    Now consider all $\centr(v)$ for all $v \in \cF_1 \sqcup \dotsc \sqcup \cF_m$ and enumerate them as $C_1, \dotsc, C_q$. Also define $\mathcal{G}_j$, $j \leq q$ as follows.
    $$
        \mathcal{G}_j = \{v \in \mathcal{F}_1 \sqcup \mathcal{F}_2 \sqcup \dotsc \sqcup \mathcal{F}_m \mid \centr(v) = C_j\}.
    $$

    The next thing to prove is the inequality
    \begin{equation}\label{sum_bound}
        \sum_{j = 1}^{q}|\shadow{s}{\cG_j(C_j)}| \leq m\binom{n}{s}.
    \end{equation}

    Consider the following sets $S_{i,j} = \shadow{s}{(\cG_j \cap \cF_i)(C_j)}$. If we can show that $S_{i,j_2} \cap S_{i,j_2} = \varnothing$ for $j_1 \neq j_2$, we are done, since 
    $$
        \sum_{j = 1}^{q}|\shadow{s}{\cG_i(C_i)}| \leq \sum_{j = 1}^{q}\sum_{i = 1}^{m}|\shadow{s}{(\cG_j \cap \cF_i)(C_j)}| \leq \sum_{i = 1}^{m}\binom{n}{s} = m\binom{n}{s}.
    $$

    To show that $S_{i,j_2} \cap S_{i,j_2} = \varnothing$ for $j_1 \neq j_2$ we only need to check that for any two vertices $u$ and $v$ from $\cF_i$ such that $\centr(u) \neq \centr(v)$ we have $|(u \setminus \centr(u)) \cap (v \setminus \centr(v))| \leq |(u \cap v) \setminus (\centr(u) \cap \centr(v))| < s$. 
    
    Assume that $|(u \cap v) \setminus (\centr(u) \cap \centr(v))| \geq s$. Let us take a set $Y \subset (u \cap v) \setminus (\centr(u) \cap \centr(v))$  such that $|Y| = s - |\centr(u) \cap \centr(v)|$. Since $M_i \cup \pi(Y)$ is a superset of $M_i$ by Lemma \ref{centre} we have that $(M_i \cup \pi(Y)) \in \Int(\cF_i)$. Since $\Int(\cF_i)$ is closed under intersection (property 5 in Theorem \ref{struct}), we get that $Z = (M_i \cup \pi(Y)) \cap \pi(u \cap v) \in \Int(\cF_i)$. It remains to notice that $Z = \pi(Y) \sqcup \pi(\centr(u) \cap \centr(v))$ and thus $|Z| = s$. This means that there exist two vertices in $\cF_i$ that intersect in exactly $s$ elements. Thus $\cF_i$ is not independent which contradicts with our assumption. 

    Let us renumber the sets $\cG_j$ in such a way that $|\shadow{s}{\cG_1(C_1)}| \geq |\shadow{s}{\cG_2(C_2)}| \dotsc$. We want to prove that the the total size of the first $h = \lceil f^{s+1}\rceil$ sets $\cG_j$ is almost the same as the total size of $\cF$. More precisely, we prove that
    \begin{equation}\label{lb_on_sum_cG}
        \sum_{j = 1}^{h}|\cG_j| = (1 - \delta - o(1))\binom{n}{r-s-1}
    \end{equation}
    holds.

    Indeed, let us take $x_1 \geq \dotsc \geq x_q$ such that $|\shadow{s}{\cG_j(C_j)}| = \binom{x_j}{s}$. Note $x_j$ are not necessarily integer. From inequality \ref{sum_bound} we obtain that $|\cG_{h+1}| \leq \frac{m}{h+1}\binom{n}{s}$. We thus have the following bound on $x_{h+1}$.
    \begin{multline*}
        \frac{(x_{h+1}-s+1)^s}{s!}\leq \binom{x_{h+1}}{s} \leq \frac{m}{h+1}\binom{n}{s} \leq \frac{en^s}{(h+1)s!} \Rightarrow \\ \Rightarrow x_{h+1}-s+1 \leq \skob{\frac{m}{h+1}}^{1/s}n = O\skob{\frac{n}{f}}.
    \end{multline*}
    
    We also have the following bound that is trivial from Theorem \ref{KrKat}.
    $$
        |\cG_j(C_j)| \leq \binom{x_j}{r-s-1}.
    $$
    Note that here we use the inequality $r - s - 1 \geq s$. 

    Combining these bounds, we obtain that
    \begin{multline*}
        \sum_{j = h+1}^{q}|\cG_j| = \sum_{j = h+1}^{q}|\cG_j(C_j)| \leq \sum_{j = h+1}^{q}\binom{x_j}{r-s-1} = \sum_{j = h+1}^{q}\frac{\binom{x_j}{r-s-1}}{\binom{x_j}{s}}\binom{x_j}{s} = \\ = \sum_{j = h+1}^{q}\binom{x_j}{s}R(x_j) \leq R(x_{h+1})\sum_{j = h+1}^{q}\binom{x_j}{s} = R(x_{h+1})\sum_{j = h+1}^{q}|\shadow{s}{\cG_j(C_j)}| \leq m\binom{n}{s}R(x_{h+1}) \leq \\ \leq \frac{s!m}{(r-s-1)!}\binom{n}{s}x_{h+1}^{r-2s-1} = O\skob{\frac{n^{r-s-1}}{f^{r-2s-2}}} = o(n^{r-s-1}).
    \end{multline*}
    
    It remains to notice that $$\sum_{j = 1}^{q}|\cG_j| = |\cF_1 \sqcup \dotsc \sqcup \cF_{m}| = (1-\delta-o(1))\binom{n}{r-s-1}$$ and thus 
    $$
    \sum_{j = 1}^{h}|\cG_j| = (1-\delta-o(1))\binom{n}{r-s-1} - \sum_{j = h+1}^{q}|\cG_j| = (1-\delta-o(1))\binom{n}{r-s-1}.
    $$

    Our next step is to find subsets $\cG^{\prime}_j$ of $\cG_j$, $j \leq h$ that have some good properties and at the same time are almost of the same size as $\cG_j$.

    Define $W = \bigcup_{j = 1}^{h} C_j$, $\tau = \ln^{s+2} n$. We want to obtain $\cG_1^{\prime}, \dotsc, \cG_{h}^{\prime}$ that satisfy the following properties.

    \begin{enumerate}
        \item $\cG^{\prime}_j \subseteq \cG_j$ for each $j \in [h]$.
        
        \item 
        $$
        \sum_{j = 1}^{h} |\cG_j| - \sum_{j = 1}^{h} |\cG^{\prime}_j| = o(n^{r-s-1}).
        $$

        \item For any $j \in [h]$ and $G \in \cG^{\prime}_j$, $G \cap W = C_j$.

        \item For any $j \in [h]$ and $X 
        \in \shadow{s}{\cGp_j(C_j)}$, $|\cGp_j(C_j \cup X)| \geq \frac{n^{r-2s-1}}{\tau}$.

        \item For any $j \in [h]$ and $X 
        \in [n] \setminus W$, $|X| \leq t$, the family $\cGp_j(C_j \cup X)$ is $\tau$-diverse.
    \end{enumerate}

    To do so we first fulfill the third condition by removing every $v \in \cG_i$ such that $v \cap W \neq C_i$. Since every such $v$ has at least $s+2$ vertices in $W$, we get that there are no more than 
    $$
        \binom{|W|}{s+2}\binom{n}{r-s-2} \leq |W|^{s+2}n^{r-s-2} \leq r^{s+2}h^{s+2}n^{r-s-2} = o(n^{r-s-1})
    $$
    removed vertices.

    To fulfill conditions 4 and 5 we perform the following algorithm. As long as there exists a pair $\cGp_i$ and $X \in [n]\setminus W$, $|X| \leq s$, we remove all $v \in \cGp_i$ that contain $X$ as a subset.

    Note that if the pair $(\cGp_i, X)$ violates condition 4, we remove at most $\frac{n^{r-2s-1}}{\tau}$ vertices at this step. If this pair violates condition 5, we can see that there exists some $i \in [n] \setminus (C_i \cup X)$ such that $\cGp_i(C_j \cup X \cup \{i\}) \geq \frac{1}{\tau}\cGp_i(C_j \cup X)$. Since $\cGp_i(C_j \cup X \cup \{i\}) \leq \binom{n}{r-s-2-|X|}$, we get that at most
    $
        \tau\binom{n}{r-s-2-|X|}
    $
    vertices are removed at this step. As we can only perform the removal at most once for each pair $(\cGp_i, X)$, the total number of removed vertices is at most
    $$
    h\tau\sum_{x = 0}^{s}\binom{n}{x}\binom{n}{r-s-2-x} + \binom{n}{s}\frac{hn^{r-2s-1}}{\tau} \leq sh\tau n^{r-s-2} + \frac{hn^{r-s-1}}{\tau} = o(n^{r-s-1}).
    $$

    Thus after the end of this procedure the sets $\cGp_i$ satisfy all conditions 1--5.

    Let us now assume that $\sum_{i}^{h}|\shadow{s}{\cGp_i}| \geq \binom{n}{s}+1$. Notice that for any $v \in \cGp_i$ and for any $X \subset [n]\setminus W$, $|X| = s - |C_i \cap C_j| =: x$ such that $X \subset v$ we have at least $|\cGp_j(X \cup C_j)| - \sum_{a \in G \setminus (X \cup C_j)} |\cGp_j(X \cup C_j \cup \{a\})|$ edges between $v$ and vertices from $\cGp_j$ such that the endpoints of these edges have common set precisely $X \cup (C_i \cap C_j)$. Using property 5 of $\cGp_j$ we can further bound the number of such edges by
    $$
    |\cGp_j(X \cup C_j)| - \sum_{a \in [n] \setminus (X \cup C_j)} |\cGp_j(X \cup C_j \cup \{a\})| \geq |\cGp_j(X \cup C_j)| - \frac{r}{\tau}|\cGp_j(X \cup C_j)| \geq \frac{\tau - r}{\tau}|\cGp_j(X \cup C_j)|
    $$

    Summing these inequalities over all pairs of $v \in \cGp_i$ and $X \subset [n]\setminus W$, $|X| = v$, we get that the number of edges inside $\cGp_i \cup \cGp_j$ is at least

    \begin{equation*}
        e(\cGp_i \cup \cGp_j) \geq \frac{\tau - r}{\tau}\sum_{X \subset [n]\setminus W,\\ |X| = x}|\cGp_i(C_i \cup X)||\cGp_j(C_j \cup X)|,
    \end{equation*}
    so the total number of edges inside $\mathcal{F} \supseteq (\cGp_1 \cup \dotsc \cup \cGp_h)$ is at least
    \begin{equation}
        \label{ineq1}
        e(\cF) \geq \frac{\tau - r}{\tau}\sum_{i < j}\sum_{X \subset [n]\setminus W,\\ |X| = x}|\cGp_i(C_i \cup X)||\cGp_j(C_j \cup X)|
    \end{equation}

    At the same time we have the following trivial inequality
    \begin{equation}
        \label{ineq2}
        \sum_{X \subset [n]\setminus W, |X| = x}|\cGp_i(C_i \cup X)||\cGp_j(C_j \cup X)| \geq \frac{1}{\binom{r}{s}}\sum_{X \subset [n]\setminus W, |X| = s}|\cGp_i(C_i \cup X)||\cGp_j(C_j \cup X)|.
    \end{equation}
    
    Indeed, on the left hand side we count each pair of vertices $u, v$ such that $u \in \cGp_i$, $v \in \cGp_j$ and $|u \cap v| \geq s$ at least once, while on the right hand side we count each of these pairs at most $\binom{|u \cap v|}{s} \leq \binom{r}{s}$ times. Combining inequalities \ref{ineq1} and \ref{ineq2}, we obtain
    $$
    e(\cF) \geq \frac{\tau-r}{\tau\binom{r}{s}}\sum_{i < j} \sum_{X \subset [n]\setminus W,\\ |X| = s} |\cGp_i(C_i \cup X)||\cGp_j(C_j \cup X)|.
    $$
    
    Now notice that there exists at least one triple $(\cGp_i, \cGp_j, X)$, $X \subset [n] \setminus W$, $|X| = s$ such that $X \in \shadow{s}{\cGp_i} \cap \shadow{s}{\cGp_j}$. We thus have that there is at least one nonzero summand in 
    $$
        \sum_{i < j} \sum_{X \subset [n]\setminus W,\\ |X| = s} |\cGp_i(C_i \cup X)||\cGp_j(C_j \cup X)|.
    $$
    For this summand we know that both $|\cGp_i(C_i \cup X)|$ and $|\cGp_j(C_j \cup X)|$ are at least $\frac{n^{r-2s-1}}{\tau}$ due to property 4. This means that in this case we have
    $$
        e(\cF) \geq \frac{\tau-r}{\binom{r}{s}\tau}\skob{\frac{n^{r-2s-1}}{\tau}}^2 > 0
    $$
    and we arrive to a contradiction since $\cF$ is independent.
    
    We may thus assume that $\sum_{i}^{h}|\shadow{s}{\cGp_i}| \leq \binom{n}{s}$.

    We are now going to prove that there exists $i \in [h]$ such that $|\cGp_i| \geq (1-\varepsilon-o(1))\binom{n}{r-s-1}$ thus completing the proof of the theorem.  

    Once again, let us renumber $\cGp_i$ in such a way that $|\cGp_1| \geq \dotsc \geq |\cGp_h|$. Furthermore let $y_1, \dotsc, y_h$ be real numbers such that $|\cGp_i| = \binom{y_i}{r-s-1}$. Clearly, $y_1 \geq \dotsc \geq y_h$.

    From Theorem \ref{KrKat} we have that
    \begin{equation*}
    \sum_{i = 1}^{h}\binom{y_i}{s} \leq \sum_{i = 1}^{h}|\shadow{s}{\cGp_i}| \leq \binom{n}{s}.
    \end{equation*}

    Now recall that 
    $$
        \sum_{i = 1}^{h}|\cGp_i| \geq \sum_{i = 1}^{h}|\cG_i| + o(n^{r-s-1}) \geq (1-\delta-o(1))\binom{n}{r-s-1} \geq (1-2\delta)\binom{n}{r-s-1},
    $$
    where the second inequality follows trivially from inequality \ref{lb_on_sum_cG}. On the other hand, we have
    $$
    \sum_{i = 1}^{h}|\cGp_i| = \sum_{i = 1}^{h}\binom{y_i}{r-s-1} = \sum_{i =1}^{h}R(y_i)\binom{y_i}{s} \leq R(y_1)\sum_{i = 1}^{h}\binom{y_i}{s} \leq \binom{n}{s}R(y_1).
    $$
    Combining these two bounds we obtain
    $$
        R(y_1) = \frac{\binom{y_1}{r-s-1}}{\binom{y_1}{s}} \geq (1-2\delta)\frac{\binom{n}{r-s-1}}{\binom{n}{s}},
    $$
    from which $y_1 \geq (1-\varepsilon^{\prime})n$ follows trivially. This in turn implies that $\cGp_i \geq (1-\varepsilon)\binom{n}{r-s-1} \geq (1-\varepsilon)\binom{n-s-1}{r-s-1}$.
\end{proof}

\section{Proof of Theorem \ref{mainTh}}

\begin{proof}
    Fix $f_0 = f\skob{\frac{r-2s-2}{r\binom{r-1}{s}}}$, $\varepsilon = \frac{f_0}{5}$, $\delta = \delta(\varepsilon)$ from Theorem \ref{stability}, $c = \min\{1, \frac{\delta f_0}{2}\}$.

    Assume that $G(n,r,s)$ is colored in at most $\frac{1 + c}{\binom{r}{s+1}}\binom{n}{s+1}$ colors.

    Let us call a color big, if the number of vertices of this color is at least $(1 - \delta)\binom{n-s-1}{r-s-1}$ and small otherwise. Note that there cannot be too many small colors. Indeed, let $t$ be the number of small colors, then the total number of vertices in $G(n,r,s)$ is at most
    $$
        (1+c)\binom{n}{r} - t\delta\binom{n}{s+1}.
    $$
    Thus
    $$
        t \leq \frac{c}{\delta}\frac{1}{\binom{r}{s+1}}\binom{n}{s+1}
    $$
    and the total number of vertices of small color is at most
    $$
        c_{small} \leq \frac{c(1-\delta)}{\delta}\binom{n}{r}.
    $$
    For each big color we know that since $\varepsilon < \frac{1}{2}$ there exists a unique $(s+1)$-element set such that all but at most $\varepsilon\binom{n-s-1}{r-s-1}$ vertices contain this set. For each big color we say that this $(s+1)$-element set is its center and all vertices of this color not containing this set are called special. Note that there are no more then 
    $$
    c_{special} \leq (1+c)\varepsilon\binom{n}{r}
    $$
    special vertices in total.

    Now let us construct an $(s+1)$-uniform hypergraph on $[n] = \{1, \dotsc, n\}$. For each big color we add an edge containing precisely the elements of its center. We thus have a hypergraph with at most 
    $$
    \frac{1 + c}{\binom{r}{s+1}}\binom{n}{s+1}
    $$
    edges.
    This means that its complementary graph contains at least
    $$
        \skob{1 - \frac{s+1}{r}\cdot\frac{1+c}{\binom{r-1}{s}}}\binom{n}{s+1} > \skob{1 - \frac{1}{\binom{r-1}{s}}+\frac{r-2s-2}{r\binom{r-1}{s}}}\binom{n}{s+1}
    $$
    edges.
    This said, we have at least $f_0\binom{n}{r}$ copies of $K_r^{(s)}$ in our hypergraph. Look at the set of vertices of one such copy. It forms a vertex in $G(n,r,s)$. Assume that this vertex is colored in a big color. Then this vertex should be special for this color, as it does not contain center of any big color. We thus have that there are at least 
    $$
        f_0\binom{n}{r}
    $$
    vertices that either belong to a small color or are special for some big color. Then
    $$
        f_0\binom{n}{r} \leq c_{small}+c_{special} \leq \skob{\frac{c(1-\delta)}{\delta}+(1+c)\varepsilon}\binom{n}{r} \Rightarrow f_0 \leq \frac{c(1-\delta)}{\delta}+(1+c)\varepsilon \leq \frac{c}{\delta}+\frac{2f_0}{5} \leq 0.9f_0.
    $$
    Contradiction.
\end{proof}

\section*{Acknowledgements}

I would like to thank A. M. Raigorodskii for the formulation of the problem and the discussion of the result.

\printbibliography

\end{document}